\documentclass[12pt]{article}

\usepackage[T1]{fontenc}
\usepackage{lmodern}
\usepackage{amsmath,amssymb,amsthm}
\usepackage[margin=27mm,top=24mm,bottom=26mm]{geometry}
\usepackage{booktabs,microtype}

\usepackage[usenames]{color}
\usepackage{amssymb}
\usepackage{amsmath}
\usepackage{amsthm}
\usepackage{amsfonts}
\usepackage{amscd}
\usepackage{graphicx}
\usepackage{xcolor}
\usepackage{float}

\usepackage[colorlinks=true,
linkcolor=webgreen,
filecolor=webbrown,
citecolor=webgreen]{hyperref}

\definecolor{webgreen}{rgb}{0,.5,0}
\definecolor{webbrown}{rgb}{.6,0,0}

\usepackage{fullpage}

\newtheorem{theorem}{Theorem}
\newtheorem{lemma}[theorem]{Lemma}
\newtheorem{corollary}[theorem]{Corollary}
\theoremstyle{remark}
\newtheorem{remark}[theorem]{Remark}
\newtheorem{example}[theorem]{Example}

\newcommand{\A}{\{0,1\}}
\newcommand{\N}{\mathbb{N}_0}
\newcommand{\Fac}{\operatorname{Fac}}
\newcommand{\pref}[2]{#1[0,#2)}
\newcommand{\bits}[1]{\texttt{#1}}
\DeclareMathOperator{\outdeg}{outdeg}
\DeclareMathOperator{\indeg}{indeg}

\title{An ``almost de Bruijn'' infinite binary word}
\author{Jeffrey Shallit\\
School of Computer Science\\
University of Waterloo\\
Waterloo, ON  N2L 3G1\\
Canada\\
\href{mailto:shallit@uwaterloo.ca}{\tt shallit@uwaterloo.ca}}

\begin{document}
\maketitle

\begin{abstract}
This paper constructs a computable infinite binary word \(\bf v\) containing every
finite binary word as a factor. Its appearance function satisfies
\(A_{\bf v}(n)=2^n+O(2^n(\log n)/n)\) as \(n\to\infty\). Thus $\bf v$
comes within a factor \(1+o(1)\) of the shortest possible prefix length
at every order. The construction uses iterated binary differences to
partition the blocks into cycles and long overlaps to join the cycles.
We give an explicit example and a formal verification in Lean~4.
\end{abstract}

\section{Introduction}

A classical construction due to Flye Sainte-Marie \cite{Flye.Sainte-Marie:1894,deBruijn:1975}
shows that, for each $k \geq 2$ and $n \geq 1$, there exists a finite
word of length $k^n + n-1$ over an
alphabet of size $k$ containing all $k^n$ blocks at least once.  Later
such a construction was given by Martin \cite{Martin:1934},
Good \cite{Good:1946}, and de Bruijn \cite{deBruijn:1946}.  Such words
have come to be known as {\it de Bruijn words}.

One might ask whether there is a {\it single\/} infinite
word such that all prefixes of length $k^n + n-1$, $n \geq 1$,
contain all $k^n$
length-$n$ blocks.  For $k \geq 3$ it is possible to construct such a word
by linking finite de Bruijn words together \cite{BH}.  But for
$k = 2$ this is not possible. 

This raises the natural question of how close we can come to an infinite
de Bruijn word in the binary case.
In this paper we construct a {\it single} infinite binary word $\bf v$ such that,
for each $n$, there is a prefix of $\bf v$ of length $2^n (1+o(1))$ containing all
$2^n$ blocks of length $n$.

\section{The appearance function}

Let \(\Sigma\) be a finite alphabet of size \(k\ge2\). Write
\(\Sigma^*\) for the set of finite words over \(\Sigma\), including the
empty word, and \(\Sigma^\omega\) for the set of one-sided infinite words.
We index letters by \(\N=\{0,1,2,\ldots\}\), writing
\({\bf w}[i,j)=w_i\cdots w_{j-1}\) for integers \(0\le i\le j\). A \emph{factor} is a contiguous block of letters.
For a finite or infinite word \(u\) and an integer \(n\ge1\), let
\(\Fac_n(u)\) be the set of its factors of length \(n\).

Following Charlier et al.~\cite{CRS}, we define the
\emph{appearance function} of \({\bf w}\in\Sigma^\omega\) by
\[
 A_{\bf w}(n)=\min\{m\in\N:\Fac_n({\bf w}[0,m))=\Fac_n({\bf w})\}
 \qquad(n\ge1).
\]
Thus \(A_{\bf w}(n)\) is the length of the shortest prefix containing every
length-\(n\) factor of \({\bf w}\). A word \({\bf w}\) is \emph{disjunctive} if every
finite word over \(\Sigma\) occurs in \({\bf w}\). In this case
\(\Fac_n({\bf w})=\Sigma^n\) for every integer \(n\ge1\). Since a prefix of
length \(m\ge n\) has only \(m-n+1\) possible starting positions, we have
\begin{equation}\label{eq:lower}
             A_{\bf w}(n)\ge k^n+n-1 \qquad(n\ge1).
\end{equation}
For a disjunctive \({\bf w}\), equality holds precisely when
the prefix \(\pref{{\bf w}}{k^n+n-1}\) is a \emph{de Bruijn word of order \(n\)}, that is,
a finite word in which each member of \(\Sigma^n\) occurs exactly once.

Over \(\A\), extension from \(n\) to \(n+2\) is always possible~\cite{BH},
whereas, as previously noted,
extension from \(n\) to \(n+1\) is impossible for \(n\ge2\).
Thus a disjunctive binary word can attain equality at every even order,
but none can do so at every order. Fishman, Merrill, and Simmons~\cite[Section~2]{FMS}
study words attaining equality at a set of orders with bounded gaps.
Our main result is the following.

\begin{theorem}\label{thm:main}
There exist a computable disjunctive word \({\bf v}\in\A^\omega\) and a real
constant \(C>0\) such that, for every finite binary word \(P\in\A^*\)
and every integer \(n\ge1\),
\begin{equation}\label{eq:main}
  2^n+n-1\ \le\ A_{P {\bf v}}(n)
  \ \le\ |P|+2^n+C\,\frac{2^n\log_2(2n)}{n}.
\end{equation}
In particular, for every fixed \(P\), including the empty word,
\(\displaystyle\lim_{n\to\infty} A_{P{\bf v}}(n)/2^n=1\).
\end{theorem}

\section{Exact extensions and binary differences}

We begin with a direct proof of the binary obstruction in the extension
theorem of Becher and Heiber~\cite{BH}.  We write
$\overline{a}$, for $a \in \{0,1\}$, to mean $1-a$.

\begin{lemma}[Binary extension obstruction]\label{lem:obstruction}
For every integer \(n\ge2\), no binary de Bruijn word \(D_n\) of order \(n\)
is a prefix of a binary de Bruijn word of order \(n+1\).
\end{lemma}
\begin{proof}
Let \(n\ge2\) and let \(D_n\) be any binary de Bruijn word of order \(n\). Regard each length-\(n\)
block as an edge from its first \(n-1\) letters to its last \(n-1\) letters.
Reading \(D_n\) traverses every edge once. Each vertex has two incoming and
two outgoing edges, so the walk ends where it starts. Hence the prefix
and suffix of \(D_n\) of length \(n-1\) coincide.

Since \(n-1>0\), the two blocks \(0^n\) and \(1^n\) cannot occupy opposite
ends of \(D_n\). At least one, say \(a^n\), lies strictly inside \(D_n\).
Its two neighbours must both be \(\overline{a}\), since \(a^n\) occurs just once.
Thus \(\overline{a} \, a^n\) has already occurred. Any extension containing
\(a^{n+1}\) must have a later run of at least \(n+1\) copies of \(a\).
That run starts after a \(\overline{a}\), so \(\overline{a} \, a^n\) occurs a second time.
This rules out a de Bruijn word of order \(n+1\).
\end{proof}

\begin{remark}
At order one, \(\bits{01}\) is a prefix of \(\bits{01100}\).
The restriction \(n\ge2\) in Lemma~\ref{lem:obstruction} is therefore
necessary under the finite-word convention used here. For each fixed
integer \(n\ge2\), Repke and Rytter~\cite[Corollary~1 and Theorem~1]{RR}
constructed a binary de Bruijn word of order \(n+1\) whose first \(2^n+n\)
letters already contain every \(n\)-bit block. This is just one letter
above the minimum for order \(n\), but the word depends on \(n\).
\end{remark}

\subsection{The difference operator}

We now work on \(\A^\omega\), adding words coordinate by coordinate
modulo two. Let \(I\) denote the identity map and \(S\) the left shift.
For every \({\bf x}=x_0x_1x_2\cdots\in\A^\omega\) and \(i\in\N\),
\[
             (I {\bf x})_i=x_i,\qquad (S{\bf x})_i=x_{i+1}.
\]
Define \(\Delta=I+S\). Thus \((\Delta {\bf x})_i=x_i+x_{i+1}\pmod 2\).
The \(i\)-th letter of \(\Delta {\bf x}\) is \(1\) exactly when the two adjacent
letters \(x_i\) and \(x_{i+1}\) differ. On finite words this is Lempel's
difference map~\cite{Lempel}.

For \(n\ge0\), let \(\Delta^n\) denote \(n\) successive applications
of \(\Delta\), with \(\Delta^0=I\). For any nonempty finite word \(u\),
write \(u^\omega=uuu\cdots\). The \emph{kernel} of \(\Delta^n\), denoted
by \(\ker(\Delta^n)\), is the set of all infinite words that  \(\Delta^n\) sends
to the all-zero word. Explicitly, put
\begin{equation}\label{eq:kernel}
 X_n=\ker(\Delta^n)
    =\{{\bf x}\in\A^\omega:(\Delta^n {\bf x})_i=0
                                  \text{ for every }i\in\N\}.
\end{equation}
Since \(\Delta(0^\omega)=0^\omega\), we have
\(X_0\subseteq X_1\subseteq X_2\subseteq\cdots\).
For every integer \(n\ge1\) let \(Y_n=X_n\setminus X_{n-1}\).
Thus \( {\bf x} \in Y_n\) precisely when the first zero word in the sequence
\({\bf x},\Delta {\bf x},\Delta^2 {\bf x},\ldots\) occurs after \(n\) applications of \(\Delta\).

\begin{example}[Testing membership in a kernel]
Take \({\bf x}=(0011)^\omega\). In each period, adjacent letters first agree,
then differ, then agree, then differ across the boundary between periods.
Successive differences therefore give
\[
 (0011)^\omega
 \xrightarrow{\ \Delta\ } (01)^\omega
 \xrightarrow{\ \Delta\ } 1^\omega
 \xrightarrow{\ \Delta\ } 0^\omega .
\]
In particular, \(\Delta^3 {\bf x}=0^\omega\) whereas \(\Delta^2 {\bf x}\ne0^\omega\).
Hence \( {\bf x}\in X_3\setminus X_2=Y_3\).
\end{example}

\section{The first sets and their cycles}

For each integer \(j\ge0\), we can construct \(X_{j+1}\) from \(X_j\) by reversing one step. For each \(y\in X_j\), solve
\(\Delta {\bf x} = {\bf y}\). There are two choices for \(x_0\), and then
\begin{equation}\label{eq:integrate}
      x_{i+1}=x_i+y_i\pmod 2\qquad(i\ge0)
\end{equation}
determines the rest of \(x\). Every member of \(X_{j+1}\) arises this way,
since \(\Delta^{j+1} {\bf x} =0^\omega\) if and only if \(\Delta x\in X_j\).

\begin{example}[Constructing \(X_0,\ldots,X_4\)]
Since \(\Delta^0=I\), only \(0^\omega\) belongs to \(X_0\).
Taking \({\bf y} =0^\omega\) in~\eqref{eq:integrate} gives the two constant words.
Taking \( {\bf y} =1^\omega\) gives the two alternating words. Thus
\[
\begin{aligned}
 X_0&=\{0^\omega\},\\
 X_1&=\{0^\omega,1^\omega\},\\
 X_2&=X_1\cup\{(01)^\omega,(10)^\omega\},\\
 X_3&=X_2\cup\{(0011)^\omega,(1100)^\omega,(0110)^\omega,(1001)^\omega\}.
\end{aligned}
\]
For instance, \({\bf y}=(01)^\omega\) instructs us alternately to keep the
current bit and to change it. With \(x_0=0\) this gives \(00110011\cdots\),
and with \(x_0=1\) it gives \(11001100\cdots\). The other two new words
come from \({\bf y}=(10)^\omega\). Finally, squaring \(I+S\) twice modulo two
gives \(\Delta^4=I+S^4\). Thus \(x\in X_4\) exactly when
\(x_{i+4}=x_i\) for every \(i\ge0\), and
\[
            X_4=\{u^\omega:u\in\A^4\}.
\]
This set includes words whose least period is one or two.
\end{example}

\begin{lemma}[Periodic decomposition]\label{lem:cycles}
For every integer \(n\ge1\), the map \({\bf x}\mapsto\pref{{\bf x}}{n}\) is a bijection
from \(X_n\) onto \(\A^n\). Let \(p_n\) be the least power of two at least
\(n\). The shift partitions \(Y_n\) into \(c_n=2^{n-1}/p_n\) cycles of
length \(p_n\).
\end{lemma}
\begin{proof}
The coefficient of \(x_{i+n}\) in \((\Delta^n {\bf x})_i\) is one. Starting with
any \(n\) bits, the equations \((\Delta^n {\bf x})_i=0\), taken in order for
\(i\ge0\), determine all subsequent bits uniquely. Thus \(|X_n|=2^n\)
and \(|Y_n|=2^{n-1}\).

The two middle terms in the expansion of \((I+S)^2\) cancel modulo two, so
\(\Delta^2=I+S^2\). Repeated squaring gives \(\Delta^p=I+S^p\)
for every power of two \(p\).
Every \( {\bf x}\in Y_n\) therefore satisfies \(S^{p_n} {\bf x} = {\bf x}\). Its least period
divides \(p_n\). A proper divisor would divide \(p_n/2\), giving
\(\Delta^{p_n/2} {\bf x}=0\) with \(p_n/2<n\), a contradiction.
For \( {\bf x} \in Y_n\), the word \(\Delta^{n-1} {\bf x}\) belongs to
\(X_1\setminus X_0=\{1^\omega\}\).
Since \(S\) commutes with \(\Delta\), the set \(Y_n\) is invariant under \(S\).
Counting its elements gives the stated number of cycles.
\end{proof}

Table~\ref{tab:cycles} groups \(X_4\) by the first set \(X_j\) to which
each word belongs. The middle column gives one period per shift cycle.

\begin{table}[ht]
\centering\small
\begin{tabular}{@{}cll@{}}
\toprule
First level & Representatives & Blocks of length four\\
\midrule
0 & \bits{0} & \bits{0000} \\
1 & \bits{1} & \bits{1111} \\
2 & \bits{01} & \bits{0101 1010} \\
3 & \bits{0011} & \bits{0011 0110 1100 1001} \\
4 & \bits{0001}, \bits{0111} & \bits{0001 0010 0100 1000}\enspace \bits{0111 1110 1101 1011}\\
\bottomrule
\end{tabular}
\caption{The sixteen four-letter prefixes of the members of \(X_4\).}
\label{tab:cycles}
\end{table}

\section{Joining periodic words by overlaps}

We first bound the length of a word obtained by identifying equal
suffixes and prefixes. We then choose where to start reading each cycle
so as to control this bound.

\begin{lemma}[Overlaps]\label{lem:join}
Let \(d\ge0\) and \(c\ge1\) be integers. Let \(s_1,\ldots,s_c\) be finite
binary words of lengths at least \(d\). For each \(z\in\A^d\), let \(b_z\)
be the number of these words starting with \(z\) minus the number ending
with \(z\), and put \(B=\sum_{z\in\A^d}|b_z|\). There is a finite word
\(U\) containing every \(s_i\) as a contiguous block and satisfying
\[
             |U|\le \sum_{i=1}^{c}(|s_i|-d)+d(2^d+B).
\]
\end{lemma}
\begin{proof}
Represent each word by a directed edge from its length-\(d\) prefix to
its length-\(d\) suffix. Whenever two distinct edges are consecutive,
join the corresponding words by identifying the \(d\) common letters.
This replaces two edges by one, preserves every difference
\(b_z=\outdeg(z)-\indeg(z)\), and preserves the sum of the lengths
minus \(d\) per word. Each original word remains a block of a current word.

Continue until no join is possible. At any vertex with an incoming edge
there can be at most one outgoing edge, since otherwise one could choose
an outgoing edge distinct from the incoming one. At a vertex without an
incoming edge the outdegree equals \(b_z\). Summing the outdegrees shows
that at most \(2^d+B\) words remain. Concatenating them gives the bound.
\end{proof}

\begin{example}[Joining the eight binary triples]
Take \(d=2\) and let the \(s_i\) be all eight words of length three.
Each two-letter word occurs twice as a prefix and twice as a suffix,
so \(b_z=0\) for all four vertices and \(B=0\).
Lemma~\ref{lem:join} gives the upper bound \(8(3-2)+2(4+0)=16\).

In this example we can make seven joins, leaving a single word.
The edge labels in the following walk give the order of the triples.
\[
 00\xrightarrow{000}00\xrightarrow{001}01\xrightarrow{011}11
 \xrightarrow{111}11\xrightarrow{110}10\xrightarrow{101}01
 \xrightarrow{010}10\xrightarrow{100}00 .
\]
For instance, the first two triples, \bits{000} and \bits{001}, share
\bits{00} and give \bits{0001}. The next triple \bits{011} shares
\bits{01} with the end of this word, giving \bits{00011}.
Continuing in this way yields
\[
                 U=\bits{0001110100},\qquad |U|=8(3-2)+2=10 .
\]
Each join saves two letters. The bound of \(16\) allows for as many as
four words to remain after joining, while this walk uses just one.
\end{example}

\begin{lemma}[Choice of starting positions]\label{lem:balance}
Let \(c\ge1\) and \(\ell\ge d\ge0\) be integers. Given \(c\) periodic
infinite binary words, one can select a length-\(\ell\) block of each,
by choosing its starting position, so that the resulting \(B\) of
Lemma~\ref{lem:join} satisfies \(B^2\le 2^{d+1}c\).
\end{lemma}
\begin{proof}
Process the words in order, initially setting all \(b_z=0\). For the next
word choose a starting position whose length-\(d\) prefix \(u\) minimizes
the current \(b_u\) among all its possible prefixes. The suffix \(v\) of the
selected block is also a possible prefix, at a position \(\ell-d\) places
later. Thus \(b_u\le b_v\). If \(u\ne v\), the increase in \(\sum_z b_z^2\) is
\[
 (b_u+1)^2-b_u^2+(b_v-1)^2-b_v^2=2+2(b_u-b_v)\le2.
\]
If \(u=v\), the sum is unchanged. Hence \(\sum_z b_z^2\le2c\), and
Cauchy--Schwarz gives \(B^2\le2^d\sum_z b_z^2\le2^{d+1}c\).
\end{proof}

\section{Construction of the infinite word}

At order \(n\ge1\), regard the binary words of length \(n\) as the edges of
the de Bruijn graph on words of length \(n-1\). The length-\(n\) prefixes
of the members of \(X_{n-1}\) give one outgoing and one incoming edge at
each vertex. Indeed, the first \(n-1\) letters determine a unique member
of \(X_{n-1}\), and the shift permutes this set. The remaining \(2^{n-1}\)
edges come from \(Y_n\). We now show how to write these new blocks in
a word of length close to \(2^{n-1}\).

Set \(r_0=3\). For every integer \(n\ge1\), put
\[
 r_n=3(\lfloor\log_2 n\rfloor+1),\qquad d_n=\max\{0,n-r_n\}.
\]
At level \(n\) we read enough of each period to include blocks of the next
\(r_n\) orders as well. When longer blocks from those cycles are needed,
we can afford to write them individually.

\begin{lemma}[The new cycles]\label{lem:stage}
For every integer \(n\ge1\) one can construct a finite word \(U_n\)
containing \(\pref{{\bf x}}{q}\) for every \({\bf x}\in Y_n\) and every integer
\(1\le q\le n+r_n\). There is an absolute constant \(K>0\) such that
these words satisfy, for all integers \(n\ge1\),
\[
              |U_n|\le 2^{n-1}+K\,\frac{2^n\log_2(2n)}{n}.
\]
\end{lemma}
\begin{proof}
Fix \(n\) and abbreviate \(p_n,c_n,r_n,d_n\) by \(p,c,r,d\), respectively.
From each cycle in Lemma~\ref{lem:cycles} take one representative and
read \(\ell=p+n+r\) consecutive letters of its periodic repetition.
Whatever the starting position, the first \(p\) positions include every
phase of that cycle. From each of these positions at least \(n+r\)
letters are available. This proves the required coverage before any joins.

Choose the starting positions by Lemma~\ref{lem:balance} and join the
resulting words by Lemma~\ref{lem:join}. Since \(pc=2^{n-1}\) and
\(n+r-d\le2r\), the resulting word satisfies
\begin{equation}\label{eq:cost}
       |U_n|\le c(p+n+r-d)+d(2^d+B)
            \le 2^{n-1}+2rc+d(2^d+B).
\end{equation}
For all sufficiently large \(n\), we have \(d=n-r\) and \(2^d\le2^n/n^3\).
Since \(c\le2^{n-1}/n\), the inequality \(B^2\le2^{d+1}c\) gives
\(B\le2^n/n^2\). Substitution in~\eqref{eq:cost} proves the estimate
for large \(n\). Increasing \(K\) covers the finitely many remaining orders.
\end{proof}

For each integer \(n\ge1\), let \(h_n=\lfloor n/2\rfloor\) and
\(q_n=\max\{h_n,n-r_{h_n}\}\). Define \(R_n\) by concatenating the
length-\(n\) prefixes of the members of \(X_{q_n}\), in lexicographic
order of their first \(q_n\) bits. In particular, \(R_n\) contains \(0^n\).

\begin{lemma}[The earlier cycles]\label{lem:old}
For all integers \(n,j\ge1\) with \(j+r_j<n\) and every \({\bf x}\in Y_j\),
the block \(\pref{{\bf x}}{n}\) occurs in \(R_n\). Moreover,
\(\lvert R_n\rvert=O(2^n/n^2)\) as \(n\to\infty\).
\end{lemma}
\begin{proof}
Write \(h=h_n\). If \(j\le h\), then \(j\le q_n\). Otherwise
\(r_j\ge r_h\), whence \(j<n-r_j\le n-r_h\le q_n\). In either case
\({\bf x}\in X_j\subseteq X_{q_n}\), proving the first assertion. For the
second, Lemma~\ref{lem:cycles} and \(|X_0|=1\) give
\[
   |R_n|=n2^{q_n}\le n2^h+n2^{n-r_h}.
\]
Since \(2^{r_h}>h^3\) for \(h\ge1\) and \(h\sim n/2\), the second term
is \(O(2^n/n^2)\). The first is \(o(2^n/n^2)\).
\end{proof}

\section{Proof of the main theorem}

\begin{proof}[Proof of Theorem~\ref{thm:main}]
Choose \(U_j\) as in Lemma~\ref{lem:stage} for each integer \(j\ge1\).
Starting with the single letter \(0\), define the infinite word
\[
                  {\bf v} = 0\,U_1R_1\,U_2R_2\,U_3R_3\cdots .
\]
For \(n\ge1\), denote by \(L_n\) the length of the prefix ending with \(R_n\).

Fix any integer \(n\ge1\) and any word \(a\in\A^n\).
By Lemma~\ref{lem:cycles}, there is a unique \({\bf x} \in X_n\) with
\(\pref{{\bf x}}{n}=a\). Let \(j\) be the least nonnegative integer with
\( {\bf x} \in X_j\). If \(j=0\), then \(a=0^n\) occurs in \(R_n\).
Otherwise \(1\le j\le n\) and \( {\bf x} \in Y_j\). If \(n\le j+r_j\),
Lemma~\ref{lem:stage} places \(a\) in \(U_j\). If \(n>j+r_j\),
Lemma~\ref{lem:old} places it in \(R_n\). Every binary word of length \(n\) therefore occurs in
\(\pref{ {\bf v} }{L_n}\). As \(n\) was arbitrary, \( {\bf v} \)
is disjunctive and
\(A_ {\bf v} (n)\le L_n\) for every \(n\ge1\).

It follows from the same two lemmas that, for some absolute \(K'>0\)
and every integer \(n\ge1\),
\begin{align*}
 L_n
   &=1+\sum_{j=1}^n\bigl(|U_j|+|R_j|\bigr)\\
   &\le 1+\sum_{j=1}^n2^{j-1}
        +K'\sum_{j=1}^n\frac{2^j\log_2(2j)}{j}
    =2^n+K'\sum_{j=1}^n\frac{2^j\log_2(2j)}{j}.
\end{align*}
For \(1\le j\le n/2\), the inequality \(\log_2(2j)\le j\) bounds the
corresponding sum by \(2^{\lfloor n/2\rfloor+1}\).
For \(n/2<j\le n\), the factor \(\log_2(2j)/j\) is at most
\(2\log_2(2n)/n\). Consequently
\[
 \sum_{j=1}^n\frac{2^j\log_2(2j)}{j}
 \le 2^{\lfloor n/2\rfloor+1}
      +4\,\frac{2^n\log_2(2n)}{n}
 = O\!\left(\frac{2^n\log_2(2n)}{n}\right).
\]
This proves the upper bound for \(A_ {\bf v} (n)\), with an absolute constant
\(C\) chosen large enough to include the finitely many small orders.

All steps are effective. At level \(j\) one can enumerate \(X_j\) from
the \(2^j\) possible initial words, identify the cycles and compare
their finitely many starting positions. Fixing the order of enumeration
and always taking the first available choice makes \( {\bf v} \) computable.

Finally, let \(P\) be any finite binary word. The infinite words \( {\bf v}\)
and \(P {\bf v} \) both contain every finite binary word. Hence
\(A_{P {\bf v}}(n)\le |P|+A_{\bf v}(n)\) for every \(n\ge1\).
Together with~\eqref{eq:lower} this proves~\eqref{eq:main}.
Dividing by \(2^n\) and letting \(n\to\infty\) for fixed \(P\) gives
the limit.
\end{proof}

It would also be possible to consider how many length-$n$ blocks appear
in the prefixes of length $1,2,4,8,\ldots$ of $\bf v$.  We immediately get
the following corollary.
\begin{corollary}
For $n\geq 1$, the prefix of length $2^n$ of $\bf v$ contains at least
$2^n(1-o(1))$ distinct blocks of length $n$.
\end{corollary}

\section{Formal verification}

The Lean~4 theorem \texttt{Binary.main} in \texttt{BinaryWord.lean}
establishes the existence of a disjunctive word \({\bf v}\) and a function
\(T\) such that, for all integers \(n\ge1\) and \(m\ge0\), every
\(n\)-bit word occurs in \(\pref{ {\bf v} }{m}\) if and only if \(T(n)\le m\).
Thus \(T(n)=A_ {\bf v} (n)\). It proves both \(A_{\bf v} (n)/2^n\to1\) and
\[
 n(A_{\bf v}(n)-2^n)\le 768(r_n+1)2^n
                      \qquad\text{for every integer }n\ge1.
\]
The theorem \texttt{Binary.prescribed} treats any finite prefix \(P\)
with \(768+|P|\) in place of \(768\). The formalization uses classical
choice. The proof above describes how to make the choices effectively.

The files \texttt{Certificates.lean} and \texttt{Verify.lean} establish
the values of \(A_{\bf w}(n)\) for \(1\le n\le12\) in the example below.
For each order the Lean kernel checks one position for each block and
excludes any earlier occurrence of the last new block. We checked the
proofs with Lean and Mathlib v4.24.0 using only the standard axioms.

\section{An explicit example}\label{sec:example}

For the direct construction of \( {\bf v}\), enumerate the cycles of \(Y_n\) by
their least initial \((n-1)\)-bit words. Choose the earliest minimizing
phase in Lemma~\ref{lem:balance}. Starting with the least unused segment,
extend first to the right and then to the left as far as possible,
always taking the least available index. The program \texttt{tail.py}
implements these choices.

To obtain shorter prefixes at small orders we prescribe an initial word
\(P\) of \(1{,}054{,}146\) bits and put \( {\bf w} =P {\bf v}\). Starting with
\bits{01100}, the program \texttt{generate.py} treats the missing
blocks of each order from 3 to 20 as edges of the corresponding
de Bruijn graph. It partitions the edges into trails and appends them
using the longest available overlap. The first 512 bits of \(P\),
read in order across the rows, are
\begin{center}
\small\ttfamily
0110001011101001111000001101100100010101111101111110001110011000\\
0001011010100001001011110101100001111111001010010011010001100111\\
0110111000100000001010101001100101100110111100111110000000011101\\
0101101101001010111011101111110100000100011110110001101011100100\\
1000011000101000100111000010111111110110101101000011100011000010\\
0001010011101000101100010010010100000011001001111110000110100110\\
1101100000101011001010100011101111011100111001011100000111100100\\
0001100110011111111100010001000000000100110001111101010010110111
\end{center}
Table~\ref{tab:thresholds} reports the values of both appearance functions. For \( {\bf w}\), the last column gives the block whose first occurrence
ends at position \(A_{\bf w} (n)\), counting positions from one.

\begin{table}[ht]
\centering\small
\setlength{\tabcolsep}{7pt}
\renewcommand{\arraystretch}{1.04}
\begin{tabular}{@{}rrrrrr@{}}
\toprule
\(n\)&\(2^n+n-1\)&\(L_n\)&\(A_{\bf v}(n)\)&\(A_{\bf w}(n)\)&Last new block in \({\bf w}\)\\
\midrule
1 & 2 & 7 & 2 & 2 & \bits{1}\\
2 & 5 & 21 & 8 & 5 & \bits{00}\\
3 & 10 & 40 & 36 & 11 & \bits{111}\\
4 & 19 & 90 & 64 & 23 & \bits{0000}\\
5 & 36 & 154 & 86 & 44 & \bits{11111}\\
\addlinespace[2pt]
6 & 69 & 294 & 234 & 85 & \bits{100101}\\
7 & 134 & 542 & 472 & 153 & \bits{1010101}\\
8 & 263 & 1\,118 & 975 & 292 & \bits{11111111}\\
9 & 520 & 1\,854 & 1\,853 & 564 & \bits{111000101}\\
10 & 1\,033 & 3\,390 & 3\,056 & 1\,092 & \bits{0110000011}\\
\addlinespace[2pt]
11 & 2\,058 & 6\,238 & 5\,872 & 2\,151 & \bits{10000000010}\\
12 & 4\,107 & 12\,126 & 11\,338 & 4\,253 & \bits{111111111111}\\
13 & 8\,204 & 23\,199 & 22\,349 & 8\,464 & \bits{0110111111111}\\
14 & 16\,397 & 45\,473 & 43\,662 & 16\,728 & \bits{01111111100000}\\
15 & 32\,782 & 88\,356 & 86\,383 & 33\,269 & \bits{011100000110000}\\
\addlinespace[2pt]
16 & 65\,551 & 186\,661 & 182\,499 & 66\,323 & \bits{1111111111111111}\\
17 & 131\,088 & 317\,991 & 313\,622 & 132\,404 & \bits{00111101011100110}\\
18 & 262\,161 & 581\,165 & 571\,925 & 264\,195 & \bits{111111111111111111}\\
19 & 524\,306 & 1\,098\,813 & 1\,089\,068 & 527\,616 & \bits{1110010110010010000}\\
20 & 1\,048\,595 & 2\,135\,121 & 2\,114\,614 & 1\,054\,146 & \bits{11001101101110010010}\\
\bottomrule
\end{tabular}
\caption{The counting bound, the end \(L_n\) of stage \(n\) in \({\bf v}\),
and the appearance functions of \({\bf v}\) and \({\bf w} =P {\bf v}\).}
\label{tab:thresholds}
\end{table}

Independent exhaustive scans in Python and Lean agree on the values of
both appearance functions through order 20.
At that order \(A_{\bf w} (20)\) exceeds the counting bound
by \(5551\) bits, about \(0.529\%\). Every infinite continuation
of \(P\) gives the same values of \(A_{\bf w}(n)\) for \(1\le n\le20\).

\section{Declaration of AI usage}

Almost all of the results in this paper were obtained by GPT 6.3 Astra.

\appendix
\section{Reproducing the computations}

An archive with the LaTeX source, the Lean project,
the two finite examples, the generating programs and the verification
log is available at \url{https://cs.uwaterloo.ca/~shallit/papers.html} 
. In each text file the final line break is excluded from the bit count.

\begin{center}
\small
\begin{tabular}{@{}lp{0.64\linewidth}@{}}
\toprule
File & Contents\\
\midrule
\texttt{word.txt} & The prescribed word \(P\) of \(1{,}054{,}146\) bits.\\
\texttt{direct.txt} & The first \(L_{20}=2{,}135{,}121\) bits of \({\bf v}\).\\
\texttt{thresholds.csv} & Values of \(A_{\bf w}(n)\) and last new blocks for \( {\bf w} =P {\bf v}\).\\
\texttt{direct.csv} & Values of \(A_{\bf v}(n)\), stage lengths and intermediate counts.\\
\texttt{stages.csv} & Lengths and trail counts used in constructing \(P\).\\
\texttt{verification.txt} & Compiler output, axiom dependencies and scan results.\\
\bottomrule
\end{tabular}
\end{center}

The following commands check the Lean project with Lean and Mathlib
v4.24.0 and run the finite scans. The two scans use only Lean's standard
library and are independent of the proof of Theorem~\ref{thm:main}.
\begin{verbatim}
lake update
lake exe cache get
lake build
lake env lean Verify.lean
lean --run Scan.lean word.txt 20
lean --run Scan.lean direct.txt 20
\end{verbatim}
With Python 3.9 or later the first command below regenerates both examples
and compares them with the supplied files. The second appends the initial
zero and the first twenty stages of \({\bf v}\) to the fixed word \(P\).
\begin{verbatim}
python3 verify.py --regenerate
python3 tail.py --order 20 --seed word.txt --out continuation
\end{verbatim}
Increasing the order in the second command gives successively longer
prefixes of the same infinite word \( {\bf w} \). The finite scans establish
the numerical entries for orders 13 through 20 separately from the
kernel certificates for orders 1 through 12.

\end{document}